\documentclass[12pt]{amsart}
\usepackage[T1]{fontenc}
\usepackage{amsmath,amssymb,amsfonts,amsthm}
\usepackage{mathtools}
\usepackage{mathrsfs}
\usepackage{graphicx}
\usepackage{tikz}
\usepackage{url}
\usepackage{geometry}
\usepackage{hyperref}

\newtheorem{theorem}{Theorem}[section]
\newtheorem{lemma}[theorem]{Lemma}
\newtheorem{proposition}[theorem]{Proposition}
\newtheorem{corollary}[theorem]{Corollary}
\theoremstyle{definition}

\theoremstyle{remark}
\newtheorem{remark}[theorem]{Remark}

\newcommand{\sred}{\sigma_{\mathrm{red}}}
\newcommand{\irr}{\operatorname{irr}}

\begin{document}
	
	\title[Bounds for the reduced Sigma index]{Sharp Bounds for the Reduced Sigma Index of Trees}
	
	\author{Jasem Hamoud}

\begin{abstract}
For a tree $T$, the Sigma index $\sigma(T)$ is the sum of the squared degree differences over the edges, and the reduced Sigma index $\sigma_{\mathrm{red}}(T)$ is the sum over the vertices of the terms $(d-\bar d)^2(d+2\bar d-2)$, where $d$ is the degree of the vertex and $\bar d$ is the average degree. It is shown that $\sigma_{\mathrm{red}}$ is a measure of irregularity which depends only on the degree sequence of the tree.
These results lead to the exact range of $\sred$ over all trees of a given order and over all trees of a given order and maximum degree, together with all extremal trees. 
For $\sigma$ the sharp bounds $2\le\sigma(T)\le(n-1)(n-2)^2$
are proved, and a sharp lower bound in terms of the order and the maximum degree is obtained, whose extremal trees are the stars and one exceptional tree of order seven. An exact formula for the Sigma index of caterpillars is derived.
All statements were confirmed by exhaustive computation on all trees of order at most sixteen.
\end{abstract}
	
	
	\maketitle
	
	\section{Introduction}\label{sec1}
	
Throughout this paper, let $G=(V,E)$ be a simple connected graph. Denote by $n=|V(G)|$ and $m=|E(G)|$ the number of vertices and edges, respectively. For a vertex $u\in V(G)$, let $d_G(u)$ denote its degree. In this work the main object is a tree, which is denoted by $T$, and the subscript is omitted when the graph is clear from the context.
	
A sequence $\mathscr{D}=(d_1,d_2,\ldots,d_n)$ consisting of the vertex degrees of a graph is called a \emph{graphical sequence} if there exists a graph whose vertex degrees are exactly the elements of $\mathscr{D}$, see~\cite{Tripathi2008Tyagi}. When the terms of this sequence are arranged in non-increasing order, $d_1\ge d_2\ge\cdots\ge d_n$, it is referred to as the \emph{degree sequence} of the graph.

Several measures of \emph{graph irregularity} quantify how uneven the vertex degrees of a graph are. Among them is the degree variance studied
in~\cite{Bell1992}. 
One of the best known measures is the \emph{Albertson index}, introduced in~\cite{albertson1997irregularity}. For a tree $T$ it is defined as
	\begin{equation}\label{eq1intro}
		\irr(T)=\sum_{uv\in E(T)}|d_T(u)-d_T(v)|,
	\end{equation}
and further studied in~\cite{abdo2014total,abdo2014maximal,Furtula2015}.
	Further results on bounds for the Albertson index are found in~\cite{Abdo2018Dimitrov,Albalahi2023Alanazi,Chartrand2021Ali}.	
Topological indices are numerical parameters of graphs that capture structural properties of the underlying graph. Such indices are widely used in chemical graph theory to model molecular structures and to study physicochemical properties of chemical compounds, see~\cite{gutman2018inverse,Todeschini2000,Todeschini2009}. One such index is the \emph{Sigma index}, denoted by $\sigma(T)$, which is defined in~\cite{gutman2018inverse} as
	\begin{equation}\label{eq2intro}
		\sigma(T)=\sum_{uv\in E(T)}\left(d_T(u)-d_T(v)\right)^2 .
	\end{equation}
	This paper also considers the \emph{reduced Sigma index}. For a connected graph
$G$ of order $n\ge2$ and size $m$, let $\bar d=2m/n$ denote its average degree.
The reduced Sigma index of $G$ is defined as
\begin{equation}\label{redSigmaindex}
	\sred(G)=\sum_{v\in V(G)}\left(d_G(v)-\bar d\right)^2
	\left(d_G(v)+2\bar d-2\right).
\end{equation}
Every term of this sum is nonnegative, and $\sred(G)=0$ if and only if $G$ is
regular. Hence $\sred$ is a measure of irregularity. It can be viewed as a
weighted form of the degree variance studied in~\cite{Bell1992}.

The index $\sred$ is closely related to the first Zagreb index $M_1$, introduced
in~\cite{gutman1972total}, to the second Zagreb index $M_2$, introduced
in~\cite{gutman1975acyclic}, and to the forgotten index, studied
in~\cite{FurtulaGutman2015}. Their definitions are recalled in
Section~\ref{sec2}. Consider the two auxiliary quantities
\[
RF(G)=\sum_{v\in V(G)}d_G(v)\left(d_G(v)-1\right)^2,
\qquad
RM_2(G)=\sum_{uv\in E(G)}\left(d_G(u)-1\right)\left(d_G(v)-1\right).
\]
They satisfy
\[
\sred(G)=RF(G)-n\,\bar d\,(\bar d-1)^2
\quad\text{and}\quad
\sigma(G)=RF(G)-2RM_2(G).
\]
For a tree $T$ of order $n$, the difference $RF(T)-\sred(T)$ equals
\begin{equation}\label{eqconstant}
	c_n=\frac{2(n-1)(n-2)^2}{n^2},
\end{equation}
which depends only on the order. Consequently, $\sred$ and $RF$ have the same
extremal trees in every class of trees of fixed order.

Among important classes of trees, \emph{caterpillars}, that is trees whose
deletion of all pendant vertices results in a path, play a significant role in
chemical graph theory~\cite{zhang2022random}. Irregularity measures of graphs
were further investigated in~\cite{abdo2014maximal}. The Sigma index
of trees with prescribed degree sequences was studied
in~\cite{HamoudwithDuaa,HamoudwithDuaaPn2}, and extremal results for Zagreb
indices of trees are found in~\cite{Gutman2013Goubko,Borovicanin2015}.

The contributions of the present paper are the following. 
First, the exact minimum and maximum of $\sred$ over all trees of order $n$ are determined, together with the extremal trees. 
Second, the same problem is solved for trees of order $n$ with maximum degree $\Delta$. 
Third, the sharp bounds $2\le\sigma(T)\le(n-1)(n-2)^2$ are proved, together with the lower bound $\sigma(T)\ge\Delta^2(\Delta-1)^2/(n-1)$, which is attained exactly by the stars and by one tree of order seven. 
The bound $\sigma(T)\ge\Delta(\Delta-1)$, which does not depend on the order, is also established. Finally, exact formulas for both indices of caterpillars are given in terms of the degrees of their spines.

The paper is organized as follows. Section~\ref{sec2} contains the identities
and the elementary lemmas. Section~\ref{sec3} treats the reduced Sigma index,
Section~\ref{sec4} treats the Sigma index, and Section~\ref{sec5} treats
caterpillars. Section~\ref{sec6} reports the computational verification.
	
\section{Identities and elementary lemmas}\label{sec2}

For a graph $G$ define
\[
F(G)=\sum_{v\in V(G)}d_G(v)^3,\qquad
M_1(G)=\sum_{v\in V(G)}d_G(v)^2,\qquad
M_2(G)=\sum_{uv\in E(G)}d_G(u)d_G(v),
\]
the forgotten index, the first Zagreb index and the second Zagreb index. Recall
also the auxiliary quantities
\[
RF(G)=\sum_{v\in V(G)}d_G(v)\left(d_G(v)-1\right)^2,\qquad
RM_2(G)=\sum_{uv\in E(G)}\left(d_G(u)-1\right)\left(d_G(v)-1\right).
\]

\begin{lemma}\label{lemidentities}
For every graph $G$ with $m$ edges, the following identities hold.
\begin{align}
	\sigma(G)&=F(G)-2M_2(G),\label{id1}\\
	RF(G)&=\sum_{uv\in E(G)}\left[\left(d_G(u)-1\right)^2
	+\left(d_G(v)-1\right)^2\right]=F(G)-2M_1(G)+2m,\label{id2}\\
	RF(G)-\sigma(G)&=2RM_2(G)=2\left(M_2(G)-M_1(G)+m\right).\label{id3}
\end{align}
\end{lemma}

\begin{proof}
Every vertex $v$ is an end of exactly $d(v)$ edges. Hence, for every function
$g$ on the integers,
\begin{equation}\label{eqq01red}
	\sum_{uv\in E(G)}\left[g(d(u))+g(d(v))\right]
	=\sum_{v\in V(G)}d(v)\,g(d(v)).
\end{equation}
Applying~\eqref{eqq01red} with $g(x)=x^2$ gives
$\sum_{uv\in E(G)}\left[d(u)^2+d(v)^2\right]=F(G)$. Expanding
$\left(d(u)-d(v)\right)^2$ and summing over the edges yields~\eqref{id1}.
Applying~\eqref{eqq01red} with $g(x)=(x-1)^2$ gives the first equality
in~\eqref{id2}. The second equality follows from the expansion
$d(d-1)^2=d^3-2d^2+d$ and from $\sum_v d(v)=2m$. For every edge $uv$,
\begin{equation}\label{eqq02red}
	\left(d(u)-1\right)^2+\left(d(v)-1\right)^2-\left(d(u)-d(v)\right)^2
	=2\left(d(u)-1\right)\left(d(v)-1\right).
\end{equation}
Summation over the edges gives the first equality in~\eqref{id3}, and the
second follows from $M_1(G).$
\end{proof}

\begin{proposition}\label{propirregular}
Let $G$ be a connected graph of order $n\ge2$ with average degree $\bar d$. Then
$\sred(G)\ge0$, with equality if and only if $G$ is regular. Moreover,
\begin{equation}\label{id4}
	\sred(G)=RF(G)-n\,\bar d\,(\bar d-1)^2 .
\end{equation}
\end{proposition}

\begin{proof}
Connectivity and $n\ge2$ give $d(v)\ge1$ for every vertex $v$, and therefore
$\bar d\ge1$. Hence $d(v)+2\bar d-2>0$. Every term in~\eqref{redSigmaindex} is
therefore nonnegative, and it vanishes if and only if $d(v)=\bar d$. This proves
the first claim. For~\eqref{id4}, expansion yields
\[
\left(d-\bar d\right)^2\left(d+2\bar d-2\right)
=d^3-2d^2+\left(4\bar d-3\bar d^{\,2}\right)d
+2\bar d^{\,3}-2\bar d^{\,2}.
\]
Summation over all vertices, together with $\sum_v d(v)=n\bar d$, gives
\begin{equation} \label{eqqnew01}
\sred(G)=F(G)-2M_1(G)+2n\bar d^{\,2}-n\bar d^{\,3}.
\end{equation}
The conclusion follows from~\eqref{id2} and $2m=n\bar d$.
\end{proof}

A tree $T$ of order $n$ has $\bar d=2(n-1)/n$. Hence~\eqref{id4} becomes
$\sred(T)=RF(T)-c_n$, where $c_n$ is given by~\eqref{eqconstant}. Since $RF(T)$
depends only on the degree sequence, the same holds for $\sred(T)$. The Sigma
index depends in addition on $M_2(T)$, and~\eqref{id3} gives
\begin{equation} \label{eqqnew02}
\sigma(T)=\sred(T)+c_n-2RM_2(T).
\end{equation}

\begin{lemma}\label{leminequalities}
For every integer $d\ge1$,
\[
d(d-1)^2\ge2(d-1),
\]
with equality if and only if $d\in\{1,2\}$. For nonnegative reals $e_1,\ldots,e_k$ with sum $s>0$ and every real $p>1$,
\[
\sum_{i=1}^{k}e_i^{p}\le s^{p},
\]
with equality if and only if exactly one of the numbers $e_i$ is nonzero.
\end{lemma}
\begin{proof}
For the first claim, $d(d-1)^2-2(d-1)=(d-1)(d-2)(d+1)$, which is nonnegative for every integer $d\ge1$ and vanishes exactly for $d=1$ and $d=2$. For the second claim, every $e_i$ satisfies $e_i\le s$, hence $e_i^{p}=e_i\,e_i^{p-1}\le e_i\,s^{p-1}$, with equality if and only if $e_i=0$ or $e_i=s$. Summation over $i$ gives $\sum_i e_i^{p}\le s^{p-1}\sum_i e_i=s^{p}$. Equality requires every nonzero $e_i$ to equal $s$, and since the sum of all $e_i$ is $s$, exactly one of them is nonzero. Conversely, if exactly one is nonzero then equality is immediate.
\end{proof}
The proofs in the following sections rely on several elementary structural facts about trees, namely the degree sum, the absence of adjacent leaves, the connectedness of the subgraph induced by the vertices of degree at least two, and the lower bound $n_1\ge\Delta$ on the number of leaves. These facts are collected in the next lemma for later reference.
\begin{lemma}\label{lemtrees}
Let $T$ be a tree of order $n\ge3$ with $n_1$ leaves and maximum degree $\Delta$. Then $\sum_{v}d(v)=2(n-1)$, no two leaves are adjacent, the vertices of degree at least two induce a connected subtree, and $n_1\ge\Delta$.
\end{lemma}
\begin{proof}
The degree sum equals twice the number of edges. If two leaves were adjacent, they would form a component of $T$ isomorphic to $K_2$, contradicting connectivity and $n\ge3$. Deleting a leaf from a tree yields a tree, and deleting all leaves simultaneously yields a connected graph, which is the subtree induced by the vertices of degree at least two. Finally, $\sum_v\left(d(v)-2\right)=2(n-1)-2n=-2$, which gives $n_1=2+\sum_{d(v)\ge3}\left(d(v)-2\right)$. If $\Delta\ge3$ this is at least $2+(\Delta-2)=\Delta$, and if $\Delta=2$ then $n_1=2=\Delta$.
\end{proof}
	
A \emph{spider} $S_{k_1,\ldots,k_r}$ is the tree obtained from $r\ge3$ paths with $k_1,\ldots,k_r$ edges by identifying one end of each; a \emph{double star} is a tree with exactly two vertices of degree at least two.
	
\section{The reduced Sigma index}\label{sec3}

By~\eqref{id4}, every tree $T$ of order $n$ satisfies
\begin{equation}\label{eqq00sec3}
	\sred(T)=\sum_{v\in V(T)}d(v)\left(d(v)-1\right)^2-c_n,
	\qquad c_n=\frac{2(n-1)(n-2)^2}{n^2}.
\end{equation}
Since $c_n$ depends only on $n$, the extremal problems for $\sred$ reduce to
optimizing the sum in~\eqref{eqq00sec3} over the degree sequences of trees.
Theorem~\ref{thmredorder} determines the exact range of $\sred$ over all trees
of order $n$, and Theorem~\ref{thmreddelta} refines it when the maximum degree
$\Delta$ is also prescribed.

\begin{theorem}\label{thmredorder}
Let $T$ be a tree of order $n\ge3$. Then
\begin{equation}\label{eqq01sec3}
	\frac{2(n-2)(3n-2)}{n^2}\le\sred(T)\le
	\frac{(n-1)(n-2)^2\left(n^2-2\right)}{n^2}.
\end{equation}
The left equality holds if and only if $T$ is the path $P_n$, and the right
equality holds if and only if $T$ is the star $S_n$.
\end{theorem}

\begin{proof}
The first inequality of Lemma~\ref{leminequalities}, applied to every vertex,
gives
\[
RF(T)\ge2\sum_{v}\left(d(v)-1\right)=2(n-2),
\]
with equality if and only if every vertex has degree one or two, that is, if
and only if $T$ is a path. For the upper bound, let $e_v=d(v)-1$ for each
vertex $v$. Then $\sum_v e_v=n-2>0$ and $d(v)(d(v)-1)^2=e_v^3+e_v^2$. The
second part of Lemma~\ref{leminequalities} with $p=3$ and $p=2$ gives
\begin{equation}\label{eqq02sec3}
	RF(T)=\sum_v e_v^3+\sum_v e_v^2\le(n-2)^3+(n-2)^2=(n-1)(n-2)^2 .
\end{equation}
Equality in~\eqref{eqq02sec3} holds if and only if exactly one number $e_v$ is
nonzero, that is, if and only if $T$ is the star. Subtracting $c_n$ from the
two bounds on $RF(T)$ yields~\eqref{eqq01sec3}.
\end{proof}

\begin{theorem}\label{thmreddelta}
Let $T$ be a tree of order $n\ge3$ with maximum degree $\Delta$, and let $p$
and $r$ be the integers satisfying
\[
n-2=p(\Delta-1)+r,\qquad 0\le r<\Delta-1.
\]
Then
\begin{equation}\label{eqq03sec3}
	\Delta(\Delta-1)^2+2(n-1-\Delta)-c_n\le\sred(T)\le
	p\,\Delta(\Delta-1)^2+r^2(r+1)-c_n .
\end{equation}
The left equality holds if and only if $T$ is a path or a spider. The right
equality holds if and only if $T$ has $p$ vertices of degree $\Delta$, one
vertex of degree $r+1$ when $r>0$, and all remaining vertices are leaves.
\end{theorem}

\begin{proof}
Fix a vertex $v$ of degree $\Delta$. By Lemma~\ref{leminequalities},
\[
\sum_{w\ne v}d(w)\left(d(w)-1\right)^2
\ge2\sum_{w\ne v}\left(d(w)-1\right)=2(n-1-\Delta).
\]
Adding the contribution $\Delta(\Delta-1)^2$ of $v$ and subtracting $c_n$ gives
the lower bound. Equality holds if and only if every vertex other than $v$ has
degree one or two, that is, if and only if $T$ is a path or a spider centered
at $v$.

For the upper bound, let $e_w=d(w)-1$ and $\varphi(x)=x^3+x^2$. The numbers
$e_w$ are integers in $[0,\Delta-1]$ with sum $n-2$, and
$RF(T)=\sum_w\varphi(e_w)$. Consider a sequence of such integers which
maximizes this sum. Suppose that it contains two entries $a$ and $b$ with
$0<a\le b<\Delta-1$. Replacing them by $a-1$ and $b+1$ preserves all the
constraints and strictly increases the sum, since $\varphi$ is strictly convex
on the nonnegative reals. This contradicts maximality. Hence at most one entry
lies strictly between $0$ and $\Delta-1$. Consequently, a maximizing sequence
consists of $p$ entries equal to $\Delta-1$, one entry equal to $r$, and zeros
elsewhere. The corresponding degrees are positive integers with sum $2(n-1)$,
and therefore they are realized by a tree. This proves the upper bound and the
equality characterization.
\end{proof}

\begin{remark}\label{remrange}
The two bounds in~\eqref{eqq03sec3} coincide if and only if $\Delta=2$ or $n\in\{\Delta+1,\Delta+2\}$. Moreover, if $\Delta+2\le n\le2\Delta$, then the trees attaining the upper bound are double stars. 
For $n>2\Delta$, no double star has maximum degree $\Delta$ and order $n$, and every tree attaining the upper bound has at least two vertices of degree $\Delta$.
\end{remark}

\section{The Sigma index}\label{sec4}

The Sigma index is not a function of the degree sequence alone, since
by~\eqref{id1} it depends on the second Zagreb index $M_2$, that is, on the way
the degrees are arranged along the edges. This section first compares $\sigma$
with the auxiliary quantity $RF$ through~\eqref{id3}, and then derives sharp
bounds for $\sigma$.

\begin{proposition}\label{propsigmared}
For every tree $T$ of order $n\ge2$, $\sigma(T)\le RF(T)$, with equality if and
only if $T$ is a star.
\end{proposition}

\begin{proof}
By~\eqref{id3},
\[
RF(T)-\sigma(T)=2\sum_{uv\in E(T)}\left(d(u)-1\right)\left(d(v)-1\right),
\]
and every term is nonnegative. A term vanishes if and only if one end of the
edge is a leaf. If $T$ has two vertices of degree at least two,
Lemma~\ref{lemtrees} shows that they are joined by a path inside the subtree
induced by such vertices, and the first edge of this path gives a positive term.
Hence equality holds if and only if $T$ has at most one vertex of degree at
least two, that is, if and only if $T$ is a star.
\end{proof}

\begin{theorem}\label{thmsigmaorder}
Let $T$ be a tree of order $n\ge3$ with $n_1$ leaves and maximum degree
$\Delta$. Then
\begin{equation}\label{eqq01sec4}
	\max\{2,\Delta\}\le n_1\le\sigma(T)\le(n-1)(n-2)^2.
\end{equation}
The equality $\sigma(T)=2$ holds if and only if $T$ is the path $P_n$, and
$\sigma(T)=(n-1)(n-2)^2$ holds if and only if $T$ is the star $S_n$.
\end{theorem}

\begin{proof}
By Lemma~\ref{lemtrees}, each leaf is adjacent to a vertex of degree at least
two. The edge joining a leaf to a neighbor of degree $d\ge2$ contributes
$(d-1)^2\ge1$ to $\sigma(T)$, and distinct leaves give distinct edges. Hence
$\sigma(T)\ge n_1$, and $n_1\ge\max\{2,\Delta\}$ by Lemma~\ref{lemtrees}. If
$\sigma(T)=2$, then $n_1=2$ and therefore $T$ is a path. Conversely, every path
$P_n$ with $n\ge3$ has exactly two edges contributing $1$, and all other edges
contribute $0$. For the upper bound, Proposition~\ref{propsigmared}
and~\eqref{eqq02sec3} give
\[
\sigma(T)\le RF(T)\le(n-1)(n-2)^2.
\]
Equality throughout forces $T$ to be the star, and a direct computation gives
$\sigma(S_n)=(n-1)(n-2)^2$.
\end{proof}

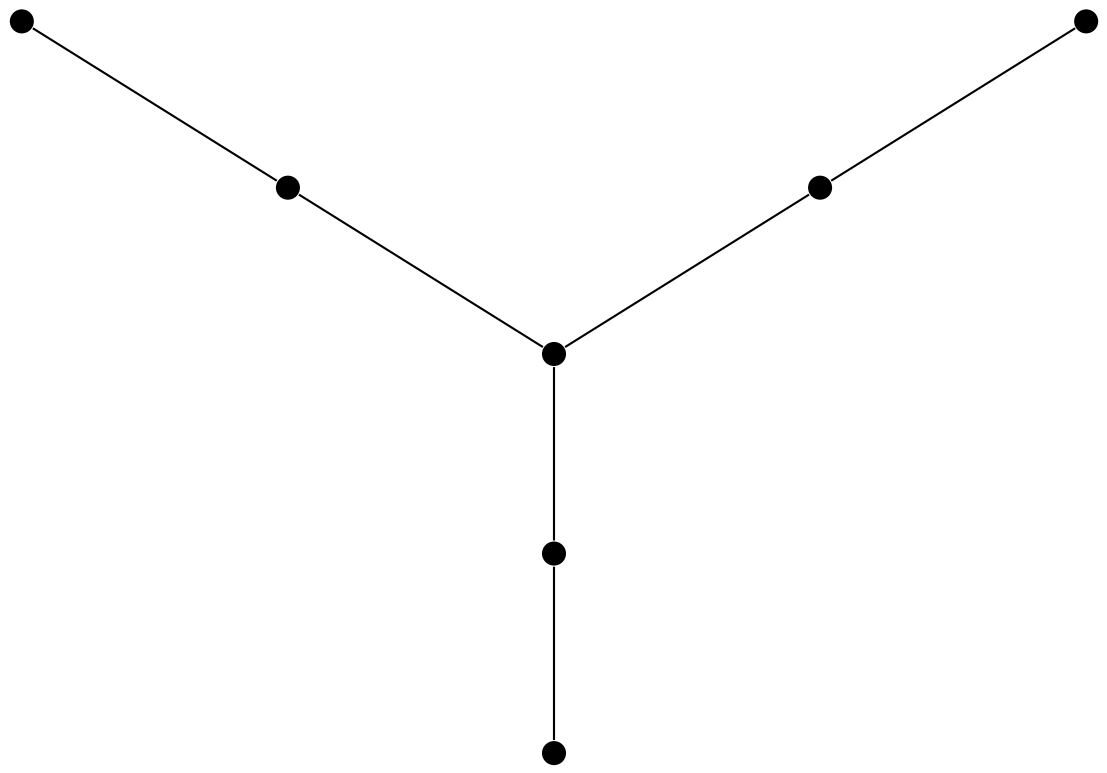
\begin{figure}[ht]
		\centering
		\begin{tikzpicture}[scale=1.1,every node/.style={circle,fill=black,inner sep=1.6pt}]
			\node (c) at (0,0) {};
			\node (a1) at (-1.6,1) {};
			\node (a2) at (-3.2,2) {};
			\node (b1) at (1.6,1) {};
			\node (b2) at (3.2,2) {};
			\node (d1) at (0,-1.2) {};
			\node (d2) at (0,-2.4) {};
			\draw (c)--(a1)--(a2);
			\draw (c)--(b1)--(b2);
			\draw (c)--(d1)--(d2);
		\end{tikzpicture}
		\caption{The spider $S_{2,2,2}$, the exceptional extremal tree of Theorem~\ref{thmsigmadelta}.} \label{fign1}
	\end{figure}

\begin{theorem}\label{thmsigmadelta}
Let $T$ be a tree of order $n\ge3$ with maximum degree $\Delta$. Then
\begin{equation}\label{eqq02sec4}
	\sigma(T)\ge\frac{\Delta^2(\Delta-1)^2}{n-1},
\end{equation}
with equality if and only if $T$ is the star $S_n$ or the spider $S_{2,2,2}$ of
order seven.
\end{theorem}
\begin{proof}
Let $v$ be a vertex of degree $\Delta\ge2$ with neighbors
$u_1,\ldots,u_\Delta$, and let $B_i$ be the component of $T-v$ containing $u_i$.
Each $B_i$ contains a leaf $\ell_i$ of $T$. Indeed, if $B_i=\{u_i\}$, then
$u_i$ is a leaf of $T$. Otherwise, $B_i$ has at least two leaves, one of them
differs from $u_i$, and it is a leaf of $T$. Let $P_i$ be the path from $v$ to
$\ell_i$ with $k_i$ edges. The paths $P_1,\ldots,P_\Delta$ are pairwise
edge-disjoint, and therefore $\sum_i k_i\le n-1$.

Let $v=x_{i0},x_{i1},\ldots,x_{ik_i}=\ell_i$ be the vertices of $P_i$, and for
$j=1,2,\ldots,k_i$ let
\[
\delta_{ij}=d(x_{i,j-1})-d(x_{ij}).
\]
The sum of these differences telescopes, and therefore
\[
\sum_{j=1}^{k_i}\delta_{ij}=d(v)-d(\ell_i)=\Delta-1.
\]
Hence $\sum_{j=1}^{k_i}|\delta_{ij}|\ge\Delta-1$, and the Cauchy--Schwarz
inequality gives
\[
(\Delta-1)^2\le\Big(\sum_{j=1}^{k_i}|\delta_{ij}|\Big)^2
\le k_i\sum_{j=1}^{k_i}\delta_{ij}^2 .
\]
Consequently,
\begin{equation}\label{eqq03sec4}
	\sigma(T)\ge\sum_{i=1}^{\Delta}\sum_{j=1}^{k_i}\delta_{ij}^2
	\ge\sum_{i=1}^{\Delta}\frac{(\Delta-1)^2}{k_i}
	\ge\frac{(\Delta-1)^2\Delta^2}{\sum_{i=1}^{\Delta}k_i}
	\ge\frac{\Delta^2(\Delta-1)^2}{n-1}.
\end{equation}
The third inequality in~\eqref{eqq03sec4} forces $k_1=\cdots=k_\Delta=k$.
If an inner vertex of $P_i$ had an incident
edge outside $P_i$, this edge would lie in $B_i$ and would belong to some $P_j$
with $j\ne i$, which is impossible. Hence every inner vertex of every $P_i$ has
degree two. The second inequality in~\eqref{eqq03sec4} forces
$k_1=\cdots=k_\Delta=k$. Equality along each path requires all numbers
$|\delta_{ij}|$, $1\le j\le k$, to be equal. If $k=1$, then $T$ is the star. If
$k\ge2$, the degrees along each path are $\Delta,2,\ldots,2,1$. For $k\ge3$ the
absolute differences include both $0$ and $1$, which is impossible. For $k=2$
the differences are $\Delta-2$ and $1$, which forces $\Delta=3$ and
$T=S_{2,2,2}$. The converse follows by direct computation.
\end{proof}
Figure~\ref{fign1} displays the spider $S_{2,2,2}$, the only extremal tree of Theorem~\ref{thmsigmadelta} that is not a star. It has order $n=7$ and maximum degree $\Delta=3$, its degree sequence is $3,2,2,2,1,1,1$, and each of its six edges contributes exactly $1$ to the Sigma index, which gives $\sigma(S_{2,2,2})=6=\frac{3^2\cdot2^2}{6}$.
\begin{proposition}\label{propsigmalinear}
Let $T$ be a tree of order $n\ge3$ with maximum degree $\Delta$. Then
\[
\sigma(T)\ge\Delta(\Delta-1).
\]
This bound is attained for $\Delta=2$ by every path, and for $\Delta=3$ by the
spider $S_{2,2,2}$.
\end{proposition}

\begin{proof}
Consider the paths $P_1,\ldots,P_\Delta$ from the proof of
Theorem~\ref{thmsigmadelta}. Every number $\delta_{ij}$ is an integer, and
therefore $\delta_{ij}^2\ge|\delta_{ij}|$. Hence
\[
\sigma(T)\ge\sum_{i=1}^{\Delta}\sum_{j=1}^{k_i}|\delta_{ij}|
\ge\Delta(\Delta-1).
\]
The equality cases stated above follow by direct computation.
\end{proof}

\section{Caterpillars}\label{sec5}

Let $T$ be a caterpillar of order $n\ge3$ that is not a star. The vertices of
degree at least two induce a path $v_1v_2\cdots v_k$ with $k\ge2$, called the
spine, and every leaf is adjacent to a spine vertex. For $i=1,2,\ldots,k$ let
$d_i=d_T(v_i)$.

\begin{proposition}\label{procaterpillar}
With the notation above,
\begin{equation}\label{eqq01sec5}
\sigma(T)=\sum_{i=1}^{k-1}\left(d_i-d_{i+1}\right)^2+(d_1-1)^3+(d_k-1)^3
+\sum_{i=2}^{k-1}(d_i-2)(d_i-1)^2,
\end{equation}
and
\begin{equation}\label{eqq02sec5}
\sred(T)=\sum_{i=1}^{k}d_i(d_i-1)^2-c_n,
\end{equation}
where $c_n$ is given by~\eqref{eqconstant}.
\end{proposition}

\begin{proof}
The edges of $T$ are the spine edges and the leaf edges. For
$i=1,2,\ldots,k-1$, the spine edge $v_iv_{i+1}$ contributes $(d_i-d_{i+1})^2$
to $\sigma(T)$. The vertex $v_1$ has exactly one neighbor on the spine, and
therefore it has exactly $d_1-1$ leaf neighbors. Similarly, $v_k$ has $d_k-1$
leaf neighbors. For $2\le i\le k-1$, the vertex $v_i$ has two neighbors on the
spine and $d_i-2$ leaf neighbors. Each leaf edge at $v_i$ contributes
$(d_i-1)^2$. Summation of these contributions gives~\eqref{eqq01sec5}.

Every leaf $u$ satisfies $d(u)\left(d(u)-1\right)^2=0$. Hence
$RF(T)=\sum_{i=1}^{k}d_i(d_i-1)^2$, and~\eqref{eqq02sec5} follows
from~\eqref{id4}.
\end{proof}

Proposition~\ref{procaterpillar} expresses both indices of a caterpillar through
the degrees of its spine. The next corollary evaluates them when every spine
vertex carries the same number $p$ of pendant leaves.

\begin{corollary}\label{corcaterpillar}
Let $T_{k,p}$ be the caterpillar with $k\ge2$ spine vertices, each carrying
exactly $p\ge1$ pendant leaves, and let $n=k(p+1)$. Then
\begin{equation}\label{eqq03sec5}
\sigma(T_{k,p})=
\begin{cases}
2p^3, & k=2,\\[2pt]
2+2p^3+(k-2)\,p\,(p+1)^2, & k\ge3,
\end{cases}
\end{equation}
and
\begin{equation}\label{eqq04sec5}
\sred(T_{k,p})=2(p+1)p^2+(k-2)(p+2)(p+1)^2-c_n .
\end{equation}
In particular,
\begin{equation}\label{eqq05sec5}
\sred(T_{2,p})=\frac{2p^3\left(p^2+3p+1\right)}{(p+1)^2}.
\end{equation}
\end{corollary}

\begin{proof}
The two end vertices of the spine have degree $p+1$, and all interior spine
vertices have degree $p+2$. For $k=2$, the spine edge contributes zero to
$\sigma$, and the $2p$ leaf edges contribute $p^2$ each. For $k\ge3$, the two
spine edges at the ends contribute $1$ each, and the remaining spine edges
contribute zero. The $2p$ leaf edges at the end vertices contribute $p^2$ each,
and the leaf edges at the $k-2$ interior vertices contribute
$(k-2)p(p+1)^2$ in total. This proves~\eqref{eqq03sec5}.

Formula~\eqref{eqq04sec5} follows from~\eqref{eqq02sec5}. For $k=2$, the order
is $n=2p+2$, and therefore
\[
c_n=\frac{2(2p+1)p^2}{(p+1)^2}.
\]
Substitution into~\eqref{eqq04sec5} gives~\eqref{eqq05sec5}.
\end{proof}
	
\section{Computational verification}\label{sec6}

The results above were tested by exhaustive computation in exact rational
arithmetic. For each order $n$ from $3$ to $16$, all non-isomorphic trees were
generated with NetworkX, which gives $32\,506$ trees in total. For each tree the
quantities $\sigma$, $\sred$, $RF$, $F$, $M_1$, $M_2$, $RM_2$, $n_1$ and
$\Delta$ were computed. The following statements held for every tree: the
identities of Lemma~\ref{lemidentities} and Proposition~\ref{propirregular},
the bounds and the equality characterizations of Theorems~\ref{thmredorder},
\ref{thmreddelta}, \ref{thmsigmaorder} and~\ref{thmsigmadelta}, and
Propositions~\ref{propsigmared} and~\ref{propsigmalinear}. Moreover, the upper
bound of Theorem~\ref{thmreddelta} was attained for each of the $105$ admissible
pairs $(n,\Delta)$. Proposition~\ref{procaterpillar} was confirmed on all
$8\,368$ caterpillars in this range which are not stars, and
Corollary~\ref{corcaterpillar} was confirmed for $2\le k\le7$ and $1\le p\le5$.

Table~\ref{tabverif} summarizes the computation. For every order it lists the
number of trees, the extreme values of both indices, and the number of trees
attaining equality in Theorem~\ref{thmsigmadelta}. The values agree with the
bounds of Theorems~\ref{thmredorder} and~\ref{thmsigmaorder}. The equality
count is one, except for $n=7$, where the spider $S_{2,2,2}$ is a second
extremal tree.

\begin{table}[ht]
\centering
\small
\renewcommand{\arraystretch}{1.25}
\begin{tabular}{rrrrrrr}
\hline
$n$ & trees & $\min\sigma$ & $\max\sigma$ & $\min\sred$ & $\max\sred$ & equality \\
\hline
3 & 1 & 2 & 2 & $14/9$ & $14/9$ & 1 \\
4 & 2 & 2 & 12 & $5/2$ & $21/2$ & 1 \\
5 & 3 & 2 & 36 & $78/25$ & $828/25$ & 1 \\
6 & 6 & 2 & 80 & $32/9$ & $680/9$ & 1 \\
7 & 11 & 2 & 150 & $190/49$ & $7050/49$ & 2 \\
8 & 23 & 2 & 252 & $33/8$ & $1953/8$ & 1 \\
9 & 47 & 2 & 392 & $350/81$ & $30968/81$ & 1 \\
10 & 106 & 2 & 576 & $112/25$ & $14112/25$ & 1 \\
11 & 235 & 2 & 810 & $558/121$ & $96390/121$ & 1 \\
12 & 551 & 2 & 1\,100 & $85/18$ & $19525/18$ & 1 \\
13 & 1\,301 & 2 & 1\,452 & $814/169$ & $242484/169$ & 1 \\
14 & 3\,159 & 2 & 1\,872 & $240/49$ & $90792/49$ & 1 \\
15 & 7\,741 & 2 & 2\,366 & $1118/225$ & $527618/225$ & 1 \\
16 & 19\,320 & 2 & 2\,940 & $161/32$ & $93345/32$ & 1 \\
\hline
\end{tabular}
\caption{Exhaustive verification over all non-isomorphic trees of order $n$
with $3\le n\le16$.}
\label{tabverif}
\end{table}
	
\section{Conclusion}\label{sec7}

In this paper the reduced Sigma index $\sred$ was introduced as a
degree-based measure of irregularity which vanishes exactly on regular graphs.
For trees, $\sred$ depends only on the degree sequence, and its sharp extremal values were determined over all trees of a given order, as well as over all trees of a given order and maximum degree. 
For the Sigma index, sharp bounds in terms of the order were proved, together with two lower bounds involving the maximum degree. Exact formulas for both indices of caterpillars were also
obtained.

The maximum of $\sigma$ over trees with given order and maximum degree $\Delta$ has been studied intensively. It is determined for chemical trees in~\cite{Kovijanic2024}, for $\Delta=5$ in~\cite{Dimitrov2026}, and for $\Delta\ge6$ and order $n\ge\Delta(\Delta-1)+1$ in~\cite{Knor2026}. For $\Delta\ge6$, the orders $n\le\Delta(\Delta-1)$ are not covered by this
characterization.

\section*{Declarations}
	\noindent\textbf{Funding.} No funding was received for this work.\\
	\textbf{Competing interests.} The author declare that they have no competing interests.\\
	\textbf{Data availability.} No datasets were generated or analyzed beyond the computations described in Section~\ref{sec6}.


\begin{thebibliography}{99}

\bibitem{abdo2014total} H.~Abdo, S.~Brandt, D.~Dimitrov, \emph{The total irregularity of a graph}, Discrete Mathematics \& Theoretical Computer Science, vol.~16, no.~1, 2014, 201--206.

\bibitem{abdo2014maximal} H.~Abdo, N.~Cohen, D.~Dimitrov, \emph{Graphs with maximal irregularity}, Filomat, vol.~28, no.~7, 2014, 1315--1322.

\bibitem{Abdo2018Dimitrov} H.~Abdo, D.~Dimitrov, I.~Gutman, \emph{Graphs with maximal $\sigma$-irregularity}, Discrete Appl. Math., vol.~250, 2018, 57--64.

\bibitem{albertson1997irregularity} M.~O.~Albertson, \emph{The irregularity of a graph}, Ars Combinatoria, vol.~46, 1997, 219--225.

\bibitem{Albalahi2023Alanazi} A.~Ali, A.~M.~Albalahi, A.~M.~Alanazi, A.~A.~Bhatti, A.~E.~Hamza, \emph{On the maximum sigma index of $k$-cyclic graphs}, Discrete Applied Mathematics, vol.~325, 2023, 58--62, \url{https://doi.org/10.1016/j.dam.2022.10.009}.

\bibitem{Chartrand2021Ali} A.~Ali, G.~Chartrand, P.~Zhang, \emph{Irregularity in Graphs}, Springer International Publishing, Cham, 2021.

\bibitem{Bell1992} F.~K.~Bell, \emph{A note on the irregularity of graphs}, Linear Algebra and its Applications, vol.~161, 1992, 45--54.

\bibitem{Borovicanin2015} B.~Borovi\'canin, \emph{On the extremal Zagreb indices of trees with given number of segments or given number of branching vertices}, MATCH Commun. Math. Comput. Chem., vol.~74, no.~1, 2015, 57--79.

\bibitem{Dimitrov2026} D.~Dimitrov, \v{Z}.~Kovijani\'c Vuki\'cevi\'c, G.~Popivoda, J.~Sedlar, R.~\v{S}krekovski, S.~Vujo\v{s}evi\'c, \emph{The $\sigma$-irregularity of trees with maximum degree 5}, Discrete Appl. Math., vol.~382, 2026, 124--136.

\bibitem{FurtulaGutman2015} B.~Furtula, I.~Gutman, \emph{A forgotten topological index}, Journal of Mathematical Chemistry, vol.~53, no.~4, 2015, 1184--1190.

\bibitem{Furtula2015} B.~Furtula, I.~Gutman, \v{Z}.~K.~Vuki\'cevi\'c, G.~Lekishvili, G.~Popivoda, \emph{On an old/new degree-based topological index}, Bulletin de l'Acad\'emie Serbe des Sciences et des Arts, Classe des Sciences Math\'ematiques et Naturelles, no.~40, 2015, 19--32.

\bibitem{Gutman2013Goubko} I.~Gutman, M.~Goubko, \emph{Trees with fixed number of pendent vertices with minimal first Zagreb index}, Bull. Int. Math. Virt. Inst., vol.~3, 2013, 161--164.

\bibitem{gutman1975acyclic} I.~Gutman, B.~Ru\v{s}\v{c}i\'c, N.~Trinajsti\'c, C.~F.~Wilcox, \emph{Graph theory and molecular orbitals. XII. Acyclic polyenes}, The Journal of Chemical Physics, vol.~62, no.~9, 1975, 3399--3405.

\bibitem{gutman2018inverse} I.~Gutman, M.~Togan, A.~Yurttas, A.~S.~Cevik, I.~N.~Cangul, \emph{Inverse problem for sigma index}, MATCH Commun. Math. Comput. Chem., vol.~79, no.~3, 2018, 491--508.

\bibitem{gutman1972total} I.~Gutman, N.~Trinajsti\'c, \emph{Graph theory and molecular orbitals. Total $\pi$-electron energy of alternant hydrocarbons}, Chemical Physics Letters, vol.~17, no.~4, 1972, 535--538.

\bibitem{HamoudwithDuaaPn2} J.~Hamoud, D.~Abdullah, \emph{Albertson index and Sigma index in trees given by degree sequences}, Chebyshevskii Sbornik, vol.~26, no.~3, 2025, \url{https://doi.org/10.22405/2226-8383-2025-26-3-2-11}.

\bibitem{HamoudwithDuaa} J.~Hamoud, D.~Abdullah, \emph{Topological indices with degree sequence $\mathscr{D}$ of tree}, Lobachevskii Journal of Mathematics, vol.~46, no.~8, 2025, 4249--4264, \url{https://doi.org/10.1134/S1995080225606769}.

\bibitem{Knor2026} M.~Knor, J.~Sedlar, R.~\v{S}krekovski, \emph{A complete characterization of maximally $\sigma$-irregular trees with prescribed maximum degree}, arXiv:2608.07402, 2026.

\bibitem{Kovijanic2024} \v{Z}.~Kovijani\'c Vuki\'cevi\'c, G.~Popivoda, S.~Vujo\v{s}evi\'c, R.~\v{S}krekovski, D.~Dimitrov, \emph{The $\sigma$-irregularity of chemical trees}, MATCH Commun. Math. Comput. Chem., vol.~91, 2024, 267--282.

\bibitem{Todeschini2000} R.~Todeschini, V.~Consonni, \emph{Handbook of Molecular Descriptors}, Wiley--VCH, Weinheim, 2000.

\bibitem{Todeschini2009} R.~Todeschini, V.~Consonni, \emph{Molecular Descriptors for Chemoinformatics}, Wiley--VCH, Weinheim, 2009, Volumes 1 and 2.

\bibitem{Tripathi2008Tyagi} A.~Tripathi, H.~Tyagi, \emph{A simple criterion on degree sequences of graphs}, Discrete Applied Mathematics, vol.~156, no.~18, 2008, 3513--3517.

\bibitem{zhang2022random} P.~Zhang, X.~Wang, \emph{Several topological indices of random caterpillars}, Methodology and Computing in Applied Probability, vol.~24, 2022, 1773--1789.

\end{thebibliography}
\end{document}